\documentclass[11pt]{amsart}

\usepackage[margin=1.12in]{geometry}
\usepackage{amsmath,amssymb,amsthm,mathtools}
\usepackage{enumitem}
\usepackage{tikz}
\usepackage[expansion=false]{microtype}
\usepackage[colorlinks=true,linkcolor=blue,citecolor=blue,urlcolor=blue]{hyperref}

\newtheorem{theorem}{Theorem}[section]
\newtheorem{proposition}[theorem]{Proposition}
\newtheorem{corollary}[theorem]{Corollary}
\newtheorem*{lemma}{Lemma}
\theoremstyle{definition}
\newtheorem{definition}[theorem]{Definition}
\theoremstyle{remark}
\newtheorem{remark}[theorem]{Remark}

\newcommand{\wt}{\widetilde}
\newcommand{\Min}{\operatorname{Min}}
\newcommand{\Lk}{\operatorname{Lk}}
\newcommand{\CAT}{\operatorname{CAT}}
\newcommand{\PGL}{\operatorname{PGL}}
\newcommand{\Z}{\mathbb Z}
\newcommand{\R}{\mathbb R}

\newcommand{\Par}{\operatorname{Par}}
\newcommand{\AffA}{\mathbb A}

\title{A group zeta function for abstract affine $\wt A_2$ complexes}
\author{Ming-Hsuan Kang}
\date{}
\hypersetup{
  pdftitle={A group zeta function for abstract affine A2 complexes},
  pdfauthor={Ming-Hsuan Kang},
  pdfsubject={A group zeta function for finite abstract affine A2 complexes},
  pdfkeywords={Ihara zeta function, abstract affine A2 complex, CAT(0) complex, centralizer, parallel set}
}

\begin{document}
\raggedbottom

\begin{abstract}
For a finite connected abstract affine complex of type $\wt A_2$, we
define a zeta function of its fundamental group.  Its logarithm counts
nonidentity conjugacy classes by twice their translation length.  The
weight of a class is the rational Euler characteristic of the centralizer
of a representative modulo the cyclic subgroup it generates.  We prove that the
weight vanishes unless an axis is parallel to an edge geodesic.  In
these directions we compute the weight on a transverse tree whose
vertices are parallel edge lines and whose edges are the chamber strips
between them.

Inversion pairs the two orientations.  We prove that the group zeta
function is the square of the quotient of the type-two edge zeta
function by the chamber zeta function with the sign of the chamber
variable reversed.  The squared denominator is the alternating product
of determinants of parabolic Poincar\'e series with the same sign
change.  Recording the closing element of each lifted gallery
distinguishes the two orientations.  In odd degree the lifted parabolic
series alone recover the individual weights, and holonomy gives a
bijection between primitive closed chamber geodesics and primitive
type-two conjugacy classes of the same degree.
\end{abstract}

\maketitle

\section{Introduction}
\label{sec:introduction}

For a finite connected graph, the Ihara zeta function counts both closed
nonbacktracking geodesics and conjugacy classes in the fundamental
group.  A closed geodesic lifts to a line in the covering tree, and the deck
transformation closing the lift gives the corresponding class.
Primitive cycles correspond to primitive classes.  Traversing a
primitive cycle $k$ times contributes the weight $1/k$ to the
logarithm of the zeta function \cite{Ihara1966,SerreTrees}.

Let $X$ be a finite connected colored triangular complex of affine
type $\wt A_2$, with universal cover $Y=\wt X$ and fundamental group
$\Gamma$.  We consider two kinds of geodesics.  An edge geodesic
continues straight according to a hexagon condition on the vertex
links.  Its oriented edges have a common type $d\in\{1,2\}$, the
increment in vertex color modulo three.  Each edge contributes $d$
to the length.  A chamber geodesic passes from triangle to triangle,
with one unit of length per step.  Write $Z_{1,d}(X,u)$ and $Z_2(X,u)$
for the corresponding Euler products over primitive closed geodesics.

The chamber zeta function enters two alternating products.  The first
alternates by dimension.  The edge factors $Z_{1,1}(X,u)$ and
$Z_{1,2}(X,u)$ occur in the numerator and the chamber factor
$Z_2(X,-u)$ in the denominator.  This quotient admits a vertex
determinant formula \cite{KLWweakA2}.
The second alternates over the standard parabolic subgroups of the
affine Weyl group.  It uses only walks between chambers and arises for
building quotients in the work of Kang--McCallum \cite{KangMcCallum}
and Kang--Yu \cite{KangYuTubes}.  What information about $\Gamma$
do these products have in common?

Our answer starts with the quotient $Z_{1,2}(X,u)/Z_2(X,-u)$ left
after removing the type-$1$ edge factor from the first product.
Give each triangle unit side length.  Call a class type~$2$ if its
oriented axes are parallel to a type-$2$ edge geodesic in $Y$.
In degree $n$ the logarithm of the quotient counts type-$2$ classes
of translation length $n/2$, with a weight determined by the
centralizer of each closing element.  The parabolic product pairs
the two orientations by inversion.  Its logarithm in odd degree
already gives the full weighted count, since type-$2$ edges contribute
only in even degrees.

\begin{figure}[htb]
\centering
\begin{tikzpicture}[x=1.04cm,y=1.04cm,font=\small,>=stealth,line cap=round]
  % The initial vertex advances half an edge at each chamber step.
  \begin{scope}
    \coordinate (p0) at (0,0);
    \coordinate (p1) at (.5,.866);
    \coordinate (p2) at (1,0);
    \coordinate (p3) at (1.5,.866);
    \fill[black!9] (p0)--(p1)--(p2)--cycle;
    \fill[black!18] (p1)--(p2)--(p3)--cycle;
    \foreach \i in {0,1,2,3}
      \draw[black!65] (\i,0)--({\i+.5},.866)--({\i+1},0);
    \draw[->,thick] (-.29,0)--(4.34,0);
    \draw[->,thick] (-.29,.866)--(4.34,.866);
    \node[left] at (-.29,0) {$L_0$};
    \node[left] at (-.29,.866) {$L_1$};
    \foreach \j in {0,1,2,3} \fill (p\j) circle (1.4pt);
    \node[below] at (p0) {$p_0$}; \node[above] at (p1) {$p_1$};
    \node[below] at (p2) {$p_2$}; \node[above] at (p3) {$p_3$};
  \end{scope}
  % A transverse endpoint represents a whole boundary line.
  \begin{scope}[shift={(5.75,0)}]
    \draw[thin,black!55] (0,0)--(0,.866);
    \foreach \y in {0,.866} \draw[black!65,fill=white] (0,\y) circle (1.8pt);
    \fill (0,.433) circle (2.7pt);
    \draw[line width=1.6pt] (1.65,0)--(1.65,.866);
    \foreach \y in {0,.866} \fill (1.65,\y) circle (2pt);
    \foreach \x in {0,1.65} {
      \node[right=2pt] at (\x,0) {$L_0$};
      \node[right=2pt] at (\x,.866) {$L_1$};
    }
    \node[below] at (0,-.18) {odd $m$};
    \node[below] at (1.65,-.18) {even $m$};
  \end{scope}
\end{tikzpicture}
\caption{A chamber strip and the fixed set of its closing transformation
on the transverse interval.}
\label{fig:strip-fixed-sets}
\end{figure}
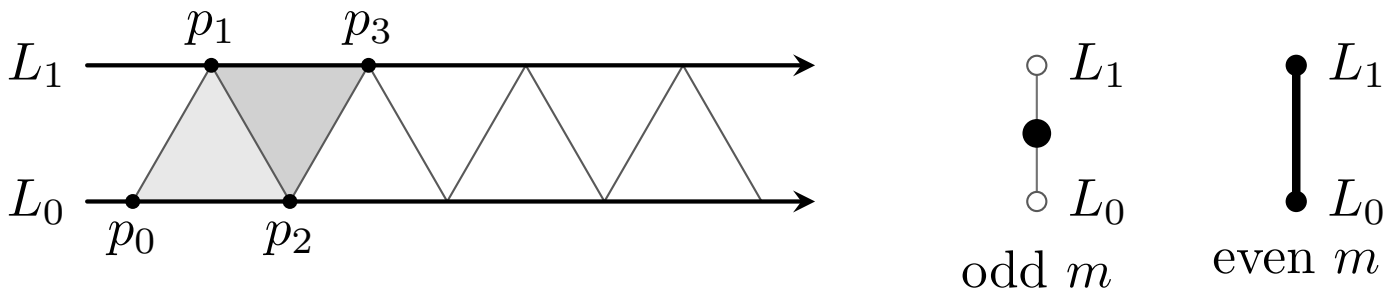

To see why weights are needed, lift a chamber geodesic to $Y$.
Its triangles form a strip bounded by two parallel edge geodesics
of type~$2$ in the direction of travel.  The initial vertices
$p_0,p_1,\ldots$ alternate between the boundaries
(Figure~\ref{fig:strip-fixed-sets}).  The deck transformation closing
a period of $m$ steps advances by $m/2$ edge lengths, preserving the
boundaries for even $m$ and exchanging them for odd $m$.

One deck transformation can preserve several such lines and strips.
Represent each parallel edge line by a vertex and each strip between
neighboring lines by an edge.  We prove that this graph is a tree.
In Figure~\ref{fig:strip-fixed-sets} the endpoints of the transverse
edge represent the entire lines $L_0$ and $L_1$.  Subdividing at the
midpoint records an invariant strip even when its boundaries are
exchanged.  For a chamber cycle traversed $k$ times, an odd shift fixes
only the midpoint, of weight $1/k$.  An even shift also fixes the
two half-edges, whose weights sum to $2/k$.  The strip then contributes
$1/k-2/k=-1/k$ to the Euler characteristic
(Proposition~\ref{prop:centralizer-coefficient-v6}).  This accounts for
the argument $-u$ in the chamber factor.

For $1\ne\gamma\in\Gamma$, the centralizer permutes the geometric
representatives closed by $\gamma$.  We remove the longitudinal
motion generated by $\gamma$ and take the rational Euler characteristic
\[
 Q_\gamma=C_\Gamma(\gamma)/\langle\gamma\rangle,\qquad
 w(\gamma)=\chi_{\rm rat}(Q_\gamma).
\]
If $C_\Gamma(\gamma)=\langle\delta\rangle$ and $\gamma=\delta^k$
with $k>0$, then $Q_\gamma$ has order $k$ and $w(\gamma)=1/k$, as
for graphs.  If the centralizer is $\Z^2$, then $Q_\gamma$ is virtually
infinite cyclic and the parallel representatives in a flat have total
weight zero.

Write $|\gamma|$ for the translation length in edge units.
Theorem~\ref{thm:global-support} shows that $w(\gamma)$ is defined for
every nonidentity class and vanishes unless its axes are parallel to
edge geodesics.  The nonzero weights occur in positive integral degrees
$2|\gamma|$, with finitely many classes in each degree.  We define
\begin{equation}\label{eq:intro-global-zeta}
 Z^{\mathrm{g}}_\Gamma(Y,u)
 =\exp\left(\sum_{[\gamma]\ne[1]}
       w(\gamma)u^{2|\gamma|}\right),
\end{equation}
omitting zero-weight summands.  Restricting the sum to the classes
whose oriented axes are parallel to type-$d$ edge geodesics gives
the directional factor $Z^{\mathrm{g}}_{\Gamma,d}(Y,u)$.
Inversion exchanges the two directions and preserves weight and
length.  Together with Theorem~\ref{thm:group-geometric} this gives
\begin{equation}\label{eq:intro-main-group}
 Z^{\mathrm{g}}_{\Gamma,2}(Y,u)=\frac{Z_{1,2}(X,u)}{Z_2(X,-u)},
 \qquad
 Z^{\mathrm{g}}_\Gamma(Y,u)
 =\left(\frac{Z_{1,2}(X,u)}{Z_2(X,-u)}\right)^2.
\end{equation}

In \eqref{eq:intro-global-zeta} we weight the actual closing element
of each cycle.  An element is primitive if it is not a proper power.
Taking powers can enlarge centralizers, and distinct primitive classes
can have the same power.  Both phenomena occur on the Klein
bottle in Section~\ref{ex:klein-bottle}.  Proposition~\ref{prop:primitive-product}
gives an Euler product when positive-power decompositions are unique
up to conjugacy and centralizers are unchanged under powers.

\paragraph{\emph{The two alternating products.}}
Let $S=\{0,1,2\}$ index the simple reflections of the affine Weyl group.
A reduced word for $w$ specifies a sequence of panel crossings, with
$s_i$ indicating the panel opposite the vertex of color $i$.
The matrix $D_w$ counts walks between chambers following this sequence.
The vertex links give the braid relations, so $D_w$ is independent
of the reduced word even when panel thickness varies.
For $I\subseteq S$ put $W_I=\langle s_i:i\in I\rangle$ and let $\ell$
denote Coxeter length.  Theorem~\ref{thm:parabolic-detection} gives
the alternating product of the parabolic Poincar\'e series $P_I(u)$
in the form
\[
 P_I(u)=\sum_{w\in W_I}D_w u^{\ell(w)},\qquad
 \operatorname{Alt}_X(u)
 :=\prod_{I\subseteq S}\det P_I(u)^{(-1)^{3-|I|}}
 =Z_2(X,u)^2.
\]
The edge--chamber product of \cite{KLWweakA2} is
$Z_{1,1}(X,u)Z_{1,2}(X,u)/Z_2(X,-u)$.  Applying
\eqref{eq:intro-main-group} to this product and to
$\operatorname{Alt}_X(-u)$ gives
\[
 Z_{1,1}(X,u)\,Z^{\mathrm{g}}_{\Gamma,2}(Y,u)
 =\frac{(1-u^3)^{\chi(X)}}{M(X,u)},
 \qquad
 Z^{\mathrm{g}}_\Gamma(Y,u)\,\operatorname{Alt}_X(-u)
 = Z_{1,2}(X,u)^2,
\]
where $M(X,u)$ is the M\"obius vertex polynomial of \cite{KLWweakA2}.

Why does the parabolic product see both directions?  After cancellation
two strip factors remain, one for each of the repeating panel orders
$012$ and $021$.  Reversing a closed gallery and cyclically shifting
its starting chamber interchanges these orders on ordinary chambers.
The two determinants agree.  A lift to $Y$ records more information.
If one gallery closes in $[\gamma]$, the other closes in $[\gamma^{-1}]$.
Thus inversion pairs the two strip factors just as it pairs the two
directional group factors in \eqref{eq:intro-main-group}.
Proposition~\ref{prop:parabolic-classwise} proves the second identity
after taking logarithms and retaining each closing class in the cocenter
of $\mathbb Q[\Gamma]$.  Restriction to type~$2$ then recovers the
contribution of the single panel order $012$.

Since each type-$2$ edge contributes two units of length,
$\log\operatorname{Alt}_X(u)$ and $\log Z^{\mathrm{g}}_\Gamma(Y,u)$
agree in odd degree.  For odd $n$, closing a lift identifies primitive
chamber cycles of length $n$ with primitive type-$2$ classes of
translation length $n/2$.  Each such element generates its centralizer
(Corollary~\ref{cor:odd-holonomy}).  M\"obius inversion thus recovers
the number of these classes from the parabolic series.

\paragraph{\emph{Related work.}}

Deitmar extended geometric zeta functions to higher rank
\cite{Deitmar-geom}, and Deitmar and Hoffman studied the relation between
rank-one geodesics and galleries for $\PGL_3$ \cite{DH}.  Higher Euler
characteristics of centralizers occur in the $p$-adic Lefschetz formula
of Deitmar and Kang \cite{DK}.  For $\PGL_3$, their proof pairs parallel
geodesics and galleries after passage to a regular finite-index subgroup.
Here the transverse tree gives the contribution of each closing class.

Robertson used a tree of axial walls and intervening strips to study
centralizers in two-dimensional Euclidean buildings
\cite[Definition~2.5 and Lemma~2.6]{Robertson}.  Our tree is built from
the prescribed colored edge lines and chamber strips, including at thin
panels.  For $\PGL_3$ quotients, the determinant formulas of
\cite{KL-PGL3,KLW-PGL3} give the geometric zeta functions.  In the
journal article, Kang and Li express the logarithmic derivative of the
edge--chamber quotient as a sum over conjugacy classes, with negative
terms for irregular elements \cite[Theorem~10.2.1]{KL-PGL3}.  Only the
arXiv version identifies the quotient, for a regular lattice $\Gamma$,
with the Euler product $Z_-(\Gamma,u)$ over primitive conjugacy classes
of negative type \cite[Theorem~10.3.1]{KL-PGL3-preprint}.  Our type-$2$ factor
recovers that function.  The full function in \eqref{eq:intro-global-zeta}
uses a symmetric metric normalization.

The link hypotheses imply that $Y$ is a metric Euclidean building.
Its intrinsic Coxeter cells may differ from the prescribed triangles
when thin panels occur.  The proof uses the existence of flat apartments
and the prescribed simplicial structure, without an ambient reductive
group or a Bruhat--Tits realization.

Section~\ref{sec:weak-a2} recalls the geometric zeta functions.
Sections~\ref{sec:transverse} and~\ref{sec:group-zeta} construct the
transverse tree and use it to prove \eqref{eq:intro-main-group}.
Section~\ref{sec:examples} treats the classical case and three examples.
Section~\ref{sec:parabolic-detection} proves the parabolic identities
and their conjugacy-class refinement.

\section{Successor geodesics and zeta functions}
\label{sec:weak-a2}

The successor rules are local.  We give them in terms of the prescribed
triangles and their links.  To compare the resulting zeta functions with
the group zeta we record the color length and the closing conjugacy class
of each cycle.

\subsection{Colored triangular complexes and links}

\begin{definition}[Colored triangular complex]
A \emph{colored triangular complex} is a pure two-dimensional simplicial
complex $X$ together with a map
\[
        \tau:X^{(0)}\longrightarrow \Z/3\Z
\]
such that the endpoints of every edge have different colors.  The
triangular faces are called \emph{chambers} and their edges
\emph{panels}.  The color of a panel is the unique color missing from
its endpoints.  A panel is \emph{thin} if exactly two chambers contain
it.  Only the specified triangular faces are used, even if the
$1$-skeleton contains other $3$-cycles.
\end{definition}

Identify a direction at $x$ with the other endpoint $y$ of an incident
edge.  Two such directions $y,z$ are adjacent in the link $\Lk_X(x)$
precisely when $\{x,y,z\}$ is a chamber.  Write
$\tau_d(x,y)=\tau(y)-\tau(x)$, represented by $0,1$ or $2$ modulo three.
The two parts of the link are
\[
 P_x=\{y\in\Lk_X(x)^{(0)}:\tau_d(x,y)=1\},\qquad
 L_x=\{y\in\Lk_X(x)^{(0)}:\tau_d(x,y)=2\}.
\]
We call their members points and lines, with incidence given by
adjacency in the link.

\begin{definition}[Weak $A_2$ link]
\label{def:weak-a2-link}
A \emph{weak $A_2$ link} is a connected bipartite graph
$H=(P\sqcup L,E)$ with $E\ne\varnothing$ that satisfies the following
conditions.
\begin{enumerate}[label=(\alph*)]
  \item There is no circuit of length less than six.
  \item Every edge lies in a hexagon.
  \item Any two edges lie in a common hexagon.
\end{enumerate}
We take all embedded hexagons as apartments.  Every such hexagon is
induced by (a).  Two vertices are \emph{opposite} if their distance
in $H$ is three.
\end{definition}

\begin{definition}[Abstract affine complex of type $\wt A_2$]
A colored triangular complex $X$ is an \emph{abstract affine complex
of type $\wt A_2$} if every vertex link, with the bipartition above, is a
weak $A_2$ link.
\end{definition}

Every pair of link vertices lies on a common hexagon, since each is
incident with an edge.  Girth six makes the hexagon isometric in the
graph metric.  Thus opposition agrees with antipodality in an apartment,
as in \cite{KLWweakA2}.  Two distinct points have a common line by the
hexagon condition, and a second such line would give a quadrilateral.
Dually, two distinct lines meet in exactly one point.  A point and a
line are opposite precisely when they are nonincident.

The adjective \emph{weak} allows thin panels.  Examples of links include
a hexagon, the incidence graph of a finite projective plane, and a
theta graph formed by internally disjoint paths of length three with
common endpoints.  In the last example any two branches form a hexagon.
A direction has degree equal to the number of chambers on the
corresponding panel, so thin and thicker panels can occur at the same
vertex.

\subsection{Successors, closed geodesics, and holonomy}

From now on $X$ is a finite connected abstract affine complex of type
$\wt A_2$, $Y=\wt X$ is its universal cover, and $\Gamma=\pi_1(X)$
acts by deck transformations on the left.

We distinguish an initial vertex in each edge or chamber.
A \emph{pointed edge} is an ordered edge $(v_0,v_1)$.  It has type
$d\in\{1,2\}$ if $\tau_d(v_0,v_1)=d$.  A \emph{pointed chamber} is a chamber together with a
choice of initial vertex $v_0$.  The other two vertices are then uniquely
ordered as $v_1,v_2$ by the condition
\[
 \tau_d(v_0,v_1)=\tau_d(v_1,v_2)=\tau_d(v_2,v_0)=1.
\]
The three choices of $v_0$ give the three pointed states of each chamber.

\begin{definition}[Edge successor]
The pointed edge $(v_1,v_2)$ is a \emph{successor} of $(v_0,v_1)$ if the
directions from $v_1$ to $v_0$ and to $v_2$ are opposite vertices in
$\Lk_X(v_1)$.
\end{definition}

The incoming direction at $v_1$ has color difference $3-d$ if
$(v_0,v_1)$ has type $d$.  Opposition exchanges the parts of the link,
so every successor again has type $d$.  The incoming and outgoing
directions make angle $\pi$ in the equilateral metric.

\begin{definition}[Chamber successor]
Write two pointed chambers in type order as
\[
 (v_0,v_1,v_2),\qquad (v_1,v_2,v_3).
\]
The second is a \emph{successor} of the first if $v_3\ne v_0$,
so the underlying chambers are distinct and share the edge $\{v_1,v_2\}$.
\end{definition}

Thus one crosses the panel opposite the initial vertex and advances
the initial color by one.  A panel in $h$ chambers gives $h-1$ possible
successors, including exactly one at a thin panel.

\begin{definition}[Edge and chamber successor geodesics]
An \emph{edge successor geodesic} is a sequence
\[
 (v_0,v_1),(v_1,v_2),\ldots
\]
in which every pointed edge is a successor of the preceding one.  A
\emph{chamber successor geodesic} is a sequence
\[
 (v_0,v_1,v_2),(v_1,v_2,v_3),\ldots
\]
with the analogous property.  A period of $r>0$ states is \emph{closed}
if the last state also has the first as a successor.  Its cyclic shifts
represent one \emph{cycle}.  A cycle is \emph{primitive} if it is not a
nontrivial repetition of a shorter cycle.
\end{definition}

The \emph{color length} $\ell_c(P)$ of a cycle $P$ of $r$ steps is
$dr$ for type-$d$ edges and $r$ for chambers.  In either case the
return of the initial color forces $3\mid r$.  We keep the orientation
when passing from a based sequence to a cycle.

A closed successor cycle also determines a conjugacy class in the
fundamental group.

\begin{definition}[Holonomy]
Choose a lift $\widetilde s_0$ of the first pointed state of a closed
successor cycle and lift one period of the cycle to
\[
 \widetilde s_0,\widetilde s_1,\ldots,\widetilde s_m.
\]
There is a unique deck transformation $\gamma\in\Gamma$ satisfying
\[
 \widetilde s_m=\gamma\widetilde s_0.
\]
Its conjugacy class is independent of the chosen lift and is called the
\emph{holonomy} of the closed cycle.  Changing the cyclic base state changes
only the representative of this conjugacy class.
\end{definition}

A primitive cycle can have imprimitive holonomy.  A root of the
closing element may move the lifted line or strip to another one.
The Klein bottle in Section~\ref{ex:klein-bottle} exhibits this
phenomenon.

\subsection{Zeta functions and the all-closed expansion}

Let $\mathcal P_{1,d}$ be the cyclic equivalence classes of primitive closed
edge successor cycles of type $d$, and let $\mathcal P_2$ be the primitive
closed chamber successor cycles.  Define
\[
 Z_{1,d}(X,u)
   =\prod_{[c]\in\mathcal P_{1,d}}(1-u^{\ell_c(c)})^{-1},
 \qquad
 Z_2(X,u)
   =\prod_{[p]\in\mathcal P_2}(1-u^{\ell_c(p)})^{-1}.
\]
Set $Z_1(X,u)=Z_{1,1}(X,u)Z_{1,2}(X,u)$.  Reversing a type-$1$
edge cycle produces a type-$2$ cycle with twice the color length, so
\begin{equation}\label{eq:edge-reversal}
 Z_{1,2}(X,u)=Z_{1,1}(X,u^2).
\end{equation}

Let $\mathcal C_{1,d}$ and $\mathcal C_2$ be the sets of all cycles of
the respective kinds, including repetitions.  If a cycle $P$ of $r$ steps has least period $s$,
write $P=Q^{\nu(P)}$ with $Q$ primitive and $\nu(P)=r/s$.
There are exactly $s=r/\nu(P)$ distinct based sequences obtained by
cyclically shifting $P$.  This is the multiplicity seen by a matrix
trace.  In the logarithm the same cycle has weight $s/r=1/\nu(P)$.
Expanding the Euler products in $\mathbb Q[[u]]$ gives
\begin{equation}\label{eq:all-closed-expansion}
 \log Z_{1,d}(X,u)
 =\sum_{[P]\in\mathcal C_{1,d}}
   \frac{u^{\ell_c(P)}}{\nu(P)},
 \qquad
 \log Z_2(X,u)
 =\sum_{[P]\in\mathcal C_2}
   \frac{u^{\ell_c(P)}}{\nu(P)}.
\end{equation}

Let $T_{1,d}$ and $T_2$ be the successor matrices on pointed edges of
type $d$ and on pointed chambers.  A row indexes the current state
and a column its successor.  In the notation of \cite{KLWweakA2},
$A_E(u)=uT_{1,1}\oplus u^2T_{1,2}$ and $A_C(u)=uT_2$.
Counting based sequences in the traces of powers gives the Hashimoto
formulas \cite{Hashimoto,KLWweakA2}
\[
 Z_{1,d}(X,u)=\det(I-u^dT_{1,d})^{-1},
 \qquad Z_2(X,u)=\det(I-uT_2)^{-1}.
\]
Both determinants are integral polynomials with constant term one.
Their reciprocals therefore belong to $1+u\Z[[u]]$.

\paragraph{\emph{The vertex factor.}}
We recall how to compute the vertex polynomial in \cite{KLWweakA2}
directly from the links.  For $\ell\in L_x$, let $h_{x\ell}$ count the
chambers containing $\{x,\ell\}$.  Set
\[
 b_x=-1+|P_x|-\sum_{\ell\in L_x}(h_{x\ell}-1).
\]
Order points below incident lines in the link of $x$, put $x$ below
all points, and place a formal element $\pi x$ above all lines.  The M\"obius values from $x$ to a
point, a line $\ell$, and $\pi x$ are $-1$, $h_{x\ell}-1$, and $b_x$,
respectively, by summing to zero over each nontrivial interval from $x$.
Identifying $f(\pi x)$ with $f(x)$ gives $M(X,u)=\det\widehat A(u)$, where
\[
 (\widehat A(u)f)(x)=(1+b_xu^3)f(x)-u\sum_{p\in P_x}f(p)
                   +u^2\sum_{\ell\in L_x}(h_{x\ell}-1)f(\ell).
\]
The edge--chamber identity of \cite{KLWweakA2} in $\Z[[u]]$ is
\begin{equation}\label{eq:known-main}
 \frac{Z_1(X,u)}{Z_2(X,-u)}
 =(1-u^3)^{\chi(X)}M(X,u)^{-1},
 \qquad
 \chi(X)=|X^{(0)}|-|X^{(1)}|+|X^{(2)}|.
\end{equation}
The quotient $Z_{1,2}(X,u)/Z_2(X,-u)$ will give one directional
factor of the global group zeta.  The sign in the chamber factor will
follow from boundary exchange in a periodic strip.

\section{Transverse geometry}
\label{sec:transverse}

A closed edge successor geodesic lifts to a periodic geodesic line, while a
closed chamber successor geodesic lifts to a periodic one-chamber-wide
strip.  The point of this section is to organize all parallel realizations
of these objects into a single transverse tree.

Give every chamber of $Y$ the Euclidean equilateral metric of side
length $1$.  Each link edge has length $\pi/3$, so every link circuit
has length at least $2\pi$.  The link condition gives local nonpositive
curvature.  The simply connected space $Y$ is therefore $\CAT(0)$,
meaning that its geodesic triangles satisfy the Euclidean comparison
inequality.  We use the resulting uniqueness of geodesics and the flat
strip theorem.

For an isometry $\gamma$, its translation length and min-set are
\[
 |\gamma|=\inf_{x\in Y}d(x,\gamma x),
 \qquad
 \Min(\gamma)=\{x\in Y:d(x,\gamma x)=|\gamma|\}.
\]
An \emph{axis} of $\gamma$ is a geodesic line on which $\gamma$ acts
by translation through the positive distance $|\gamma|$.  An isometry
admitting an axis is called hyperbolic.

\begin{lemma}[Transverse factor]
If a convex subset of $Y$ splits isometrically as $U\times\R$, then
$U$ is an $\R$-tree.
\end{lemma}

\begin{proof}
Fix $u\in U$.  If the fiber $\{u\}\times\R$ meets a triangle interior,
choose $p=(u,t)$ there.  Otherwise it is an edge path, and we choose $p$
in the interior of one of its edges.  In the slice $U\times\{t\}$,
geodesics from $p$ are perpendicular to the fiber.  Near $p$ they lie
on a single normal line in the first case, and on the finite star of
normal rays, one in each incident triangle, in the second.  Thus $U$
is locally a metric tree.  In a geodesic triangle in $U$, remove the
common initial segment of two sides.  If both remaining segments are
nontrivial, they meet at angle $\pi$ in the local tree.  Their union is
then the third side, since the slice is convex and $\CAT(0)$.  Hence
every geodesic triangle is a tripod.
\end{proof}

\begin{proposition}[$\CAT(0)$ deck geometry]
\label{prop:cat0-deck-geometry}
The universal cover $Y$ is a locally finite proper $\CAT(0)$ triangle
complex, and $\Gamma$ acts freely, properly, cocompactly,
color-preservingly, and isometrically.  Every $1\ne\gamma\in\Gamma$ is
hyperbolic and
\[
 \Min(\gamma)\cong T_\gamma\times\R,
 \qquad
 \gamma(y,t)=(y,t+|\gamma|),
\]
where the $\R$-fibers are the axes of $\gamma$ and $T_\gamma$ is an
$\R$-tree.
\end{proposition}

\begin{proof}
Local nonpositive curvature and Cartan--Hadamard give the $\CAT(0)$
structure, while finiteness of $X$ gives properness and cocompactness.
Since the discrete deck group acts properly and cocompactly on $Y$,
each deck transformation attains its translation length and hence is
semisimple.  Freeness excludes elliptic nonidentity
elements, so all nonidentity elements are hyperbolic.  The min-set
splitting for a hyperbolic isometry gives the displayed product
\cite[Chapters~II.4--II.6]{BH}.  The preceding lemma applies because
the min-set is convex.
\end{proof}

\begin{remark}[Metric building structure]
Any two points of a vertex link lie on a common hexagon of length
$2\pi$, and girth six ensures that opposite vertices of this hexagon
are at distance $\pi$.  Thus each metric vertex link is connected and
has diameter $\pi$.  Each link vertex lies on a hexagon, so every edge
of $Y$ lies in at least two triangles.  Hence
\cite[Theorem~7.3]{CharneyLytchak} implies that $Y$ is a metric Euclidean
building.  This need not identify the prescribed triangular cells with the
intrinsic Coxeter cells when thin panels occur, and it gives no
Bruhat--Tits realization.  Our arguments use the prescribed colored
simplicial structure directly.
\end{remark}

Two geodesic lines are parallel if their images have finite Hausdorff
distance.  For oriented lines we also require their positive endpoints
at infinity to agree.  The union of the lines parallel to an oriented
line $L$ is its \emph{parallel set}.  It splits as
\begin{equation}\label{eq:parallel-splitting}
 \Par(L)\cong T_L\times\R,
\end{equation}
where the $\R$-fibers are the oriented lines parallel to $L$
\cite[Chapter~II.2]{BH}.  The parallel set is convex, so its transverse
factor $T_L$ is an $\R$-tree by the lemma on transverse factors.  For the oriented
parallel class $\mathcal P$ of $L$ we also write $T_{\mathcal P}=T_L$.
The transverse coordinate specifies the line and the $\R$-coordinate
gives position along it.

\subsection{Successor lines, strips, and the transverse tree}

We give coordinates to the strip in Figure~\ref{fig:strip-fixed-sets}
so that its chamber period can be compared with the translation length
of its closing element.  Let $\mathcal S$ be the one-chamber-wide
Euclidean strip with vertices
$p_i$, $i\in\Z$, and chambers $[p_i,p_{i+1},p_{i+2}]$, where
\[
 p_{2k}=(k,0),
 \qquad
 p_{2k+1}=\left(k+\frac12,\frac{\sqrt3}{2}\right).
\]
There is exactly one vertex at each longitudinal coordinate $i/2$.
Thus a simplicial isometry of the strip preserving the positive
longitudinal direction acts by a shift $p_i\mapsto p_{i+m}$.  This
shift preserves the two boundary lines when $m$ is even and exchanges
them when $m$ is odd.

\begin{proposition}[Lifted successor objects]
\label{prop:lifted-successor-objects}
A lifted bi-infinite edge successor path is a geodesic line.  A lifted
bi-infinite chamber successor path is an isometrically embedded copy of
$\mathcal S$, and its two boundary lines are type-$2$ edge successor
geodesics.  If either object is periodic with closing element $\gamma$, its
longitudinal axis lies in $\Min(\gamma)$.
\end{proposition}

\begin{proof}
For an edge successor path, the incoming and outgoing directions are
opposite in the vertex link and hence make angle $\pi$.  The lift is a local
geodesic and therefore a global geodesic.

For a chamber sequence $C_i=(v_i,v_{i+1},v_{i+2})$, the link path at $v_i$
has successive vertices
\[
 v_{i-2},\ v_{i-1},\ v_{i+1},\ v_{i+2}.
\]
An immediate fold would identify consecutive chambers, and all other
repetitions are excluded by the colors.  Thus this is an embedded
three-edge path.  Girth six prevents any shorter ambient connection, so the
link map is isometric.  Along a shared edge the two strip triangles map
to distinct incident triangles of $Y$.  The resulting map $\mathcal S\to Y$ is therefore a
local isometry.  Every Euclidean segment in $\mathcal S$ maps to a local
geodesic of the same length in $Y$.  Since $Y$ is $\CAT(0)$, this image is
the geodesic between its endpoints.  The map therefore preserves all
distances and is an isometric embedding.

The two boundary directions have link distance three and hence are opposite
in a hexagonal apartment.  Their positive edges have type $2$.
For a periodic lift the closing element translates the edge line or
the middle axis of the strip.  This gives the asserted axis.
\end{proof}

For a cycle $P$ closed by $\gamma$, the strip coordinates give
\[
\begin{array}{c|c|c|c}
 P & \text{steps} & \ell_c(P) & |\gamma|\\ \hline
 \text{type-}d\text{ edge cycle} & r & dr & r\\
 \text{chamber cycle} & m & m & m/2
\end{array}
\]
Thus $2|\gamma|$ agrees with color length for type-$2$ edges and
chambers.  In particular an odd chamber period gives a half-integral
translation length.

We now retain only the parallel lines and strips visible to the
successor relations.  Fix an oriented parallel class $\mathcal P$
containing an oriented type-$2$ edge successor line.  Define
$\mathcal F_{\mathcal P}$ to be the incidence graph whose vertices are the
embedded oriented type-$2$ edge lines in $\mathcal P$ and whose edges are
the embedded one-chamber-wide successor strips between them.  These are
geometric images, not parametrized objects.

\begin{theorem}[Transverse successor tree]
\label{thm:transverse-successor-tree}
The graph $\mathcal F_{\mathcal P}$ is a nonempty locally finite tree.
Giving each edge length $\sqrt3/2$ identifies its realization isometrically
with a closed convex subtree of $T_L$.
\end{theorem}

\begin{proof}
We first show that the flat strip between two successor lines is tiled
by successor strips.  This gives connectedness.  We then use transverse
geodesics to rule out circuits and identify the metric realization.

Let $L_0,L_1$ be distinct line vertices of $\mathcal F_{\mathcal P}$.
In \eqref{eq:parallel-splitting} write $L_j=\{y_j\}\times\R$.
The flat strip they span is
$S=[y_0,y_1]\times\R$, the convex hull of the two fibers.
In particular it is unique and closed.  For any ambient triangle
$\Delta$, the intersection $S\cap\Delta^\circ$ is relatively closed
in $\Delta^\circ$.  Each point of this intersection is interior to
$S$ because $\partial S\subset Y^{(1)}$.
Choose a small intrinsic disk whose image lies in a Euclidean chart inside
$\Delta^\circ$.  An isometric map of a two-dimensional Euclidean disk into
such a chart is the restriction of a rigid motion, as follows by comparing
distances to three noncollinear points.  Its image therefore contains an
ambient neighborhood.  Thus $S\cap\Delta^\circ$ is also relatively open,
and connectedness gives either $\Delta^\circ\cap S=\varnothing$ or
$\Delta\subset S$.

A locally finite union of ambient edges cannot contain an open Euclidean
disk in $S$.  Thus triangle interiors are dense in $S$, including up
to its boundary.  By local finiteness $S$ is the union of these triangles and
their faces, and is a simplicial subcomplex.  Developing its adjacent unit
equilateral triangles gives the standard triangular lattice.  After choosing
the positive longitudinal direction as horizontal, its vertices have the form
$$
 q_{i,j}=\left(i+\frac j2,\frac{\sqrt3}{2}j\right),
 \qquad i\in\Z,\quad 0\leq j\leq k,
$$
for an integer $k\geq1$.  In particular its width is $k\sqrt3/2$.
If $c$ is the color of $q_{0,0}$, the lower type-$2$ edge and proper coloring
force
$$
 \tau(q_{i,j})\equiv c+2i+j\pmod3.
$$
This holds on the first triangle and propagates across every shared edge,
since its third vertex has a uniquely determined color.  The triangle
adjacency of a strip is connected.  Every intermediate row therefore has
type $2$.  A neighboring band supplies a three-edge link path at each
row vertex.  Its endpoints are opposite by girth six and the hexagon
axiom.  Consecutive rows thus bound standard successor strips.  This proves that
$\mathcal F_{\mathcal P}$ is connected and nonempty.

Fix an edge of a line vertex $L$.  Each strip incident with $L$
contains exactly one triangle on that edge.  Its third vertex lies
on the other boundary line of the strip.  Since distinct fibers of
\eqref{eq:parallel-splitting} are disjoint, this vertex determines the
other boundary and hence the strip.  The valence of $L$ is therefore
bounded by the number of triangles on the chosen edge.

Use one longitudinal coordinate from
$\Par(\mathcal P)=T_L\times\R$.  For a finite reduced circuit of strips,
choose a value $t_0$ avoiding vertices on all of its boundary lines.  The
perpendicular segments in its strips join at the same points $(y,t_0)$,
including at the last joint.  Since the circuit is reduced, the two strips
at each joint meet the boundary edge in different incident triangles.
The metric link at an interior point of the edge has one interval of
length $\pi$ for each incident triangle.  These intervals share their
two endpoints, the tangent directions.  The two normals are midpoints
of distinct intervals and hence have distance $\pi$, even when just
two triangles meet the edge.  The joined path would be a nonconstant
closed local geodesic in $Y$, which is impossible.  Thus the incidence
graph is a tree.

The same section argument applies to any reduced path, including a path
with endpoints inside edges.  Its length is its ambient geodesic length,
which the product metric identifies with distance in $T_L$.  The transverse
realization is thus isometric when each edge has length $\sqrt3/2$.
Local finiteness and a common positive edge length make this tree complete,
so its image is closed.  Its geodesic segments are ambient geodesics, hence
the image is convex.
\end{proof}

The metric tree $T_L$ parametrizes all lines parallel to $L$.
In the subtree $|\mathcal F_{\mathcal P}|$, vertices distinguish the
edge lines and edges join those bounding a chamber strip.  A periodic
line or strip projects to the corresponding closed geodesic in $X$.

\section{Centralizer weights and the group zeta}
\label{sec:group-zeta}

We first compute the contribution of one type-$2$ closing element
$\gamma$.  The lines and strips it preserves give the vertices of its
fixed tree after subdivision.  Counting these vertices and their
incidences modulo the centralizer gives the Euler characteristic of
the centralizer quotient.  In this count a line gives an edge geodesic,
and a strip gives a chamber geodesic whose sign depends on whether
$\gamma$ exchanges its boundaries (Figure~\ref{fig:strip-fixed-sets}).
The vertex stabilizers record how many times these geodesics repeat.
Summing by length gives the logarithm of the edge--chamber quotient.
Inversion accounts for type~$1$, and the weight vanishes outside the
edge directions.

By Proposition~\ref{prop:cat0-deck-geometry}, every nonidentity deck
transformation has axes.  For every such element put
\[
 C_\gamma=C_\Gamma(\gamma),\qquad
 Q_\gamma=C_\gamma/\langle\gamma\rangle.
\]
We first treat the directions represented by edge geodesics.  For
$d=1,2$, call $\gamma$ \emph{type-$d$ admissible} if its axes,
oriented in its translation direction, are parallel to an oriented
type-$d$ edge successor line.  Let $\mathcal A_d(\Gamma,Y)$ be the
set of these conjugacy classes.  In either direction we use the same
degree $2|\gamma|$.  For a type-$2$ admissible element we write
$\ell_2(\gamma)=2|\gamma|$.
The quotient may have finite stabilizers, so the ordinary Euler count
must be weighted.  A group is \emph{finitely generated and virtually free} if it
has a free subgroup of finite index and finite rank.  For such a group
$G$, its \emph{rational Euler characteristic} is
\[
 \chi_{\rm rat}(G)=\frac{\chi(F)}{[G:F]},
\]
where $F$ is any finite-index free subgroup and
$\chi(F)=1-\operatorname{rank}(F)$.  The value is independent of $F$.
It is $1/k$ for a finite group of order $k$ and zero for a virtually
infinite cyclic group.  We shall prove that this definition applies to
every $Q_\gamma$.

\begin{proposition}[Centralizers and bounded translation length]
\label{prop:centralizer-compactness}
For every $\gamma\ne1$, the action of $C_\gamma$ on $\Min(\gamma)$
 is proper and cocompact.  For every $R>0$, only finitely many conjugacy
classes satisfy $0<|\gamma|\le R$.
\end{proposition}

\begin{proof}
Choose a compact set $D$ with $\Gamma D=Y$.  If $\Min(g\gamma g^{-1})$
meets $D$, then $g\gamma g^{-1}D$ meets the closed
$|\gamma|$-neighborhood of $D$.  Properness leaves only finitely many
such conjugates.  Choose $g_1,\ldots,g_s$ representing them.  For
$x\in\Min(\gamma)$ choose $g$ with $gx\in D$ and $i$ with
$g\gamma g^{-1}=g_i\gamma g_i^{-1}$.  Then $g_i^{-1}g\in C_\gamma$
and $g_i^{-1}gx\in g_i^{-1}D$.  Thus finitely many compact translates
of $D$ meet every $C_\gamma$-orbit in $\Min(\gamma)$.

Properness is inherited from the deck action.  For the finiteness
statement, conjugate an element of translation length at most $R$ so
that its min-set meets $D$.  The resulting representative moves a point
of $D$ into its closed $R$-neighborhood.  Properness and compactness
allow only finitely many representatives.
\end{proof}

\subsection{The fixed transverse tree}

Fix a type-$2$ admissible $\gamma$ and let $\mathcal P$ be its oriented
parallel class.  Every $c\in C_\gamma$ sends axes of $\gamma$ to axes
of $\gamma$ and preserves the translation orientation.  Thus $C_\gamma$
preserves $\mathcal P$ and acts on $\mathcal F_{\mathcal P}$.  A
preserved strip may have its two boundary lines exchanged, so its
transverse midpoint can be fixed even when its endpoints move.
We therefore define the fixed subtree in the barycentric subdivision by
% Fixed vertices include strip midpoints.
\begin{equation}\label{eq:fixed-transverse-tree}
 \mathcal T_\gamma
 =\bigl(\operatorname{sd}\mathcal F_{\mathcal P}\bigr)^\gamma.
\end{equation}

\begin{proposition}[Centralizer quotient on the fixed tree]
\label{prop:centralizer-fixed-tree}
The tree $\mathcal T_\gamma$ is nonempty, and
$\ell_2(\gamma)\in3\Z_{>0}$.  The group $Q_\gamma$ acts properly and
cocompactly on $\mathcal T_\gamma$.  In particular, $Q_\gamma$ is finitely generated and virtually free.
\end{proposition}

\begin{proof}
Write $\Par(\mathcal P)=T_{\mathcal P}\times\R$.  Each $c\in C_\gamma$
permutes the oriented fibers, so
$c(y,t)=(\bar c y,t+s_c(y))$.  The map $\bar c$ preserves transverse
distances, since these are the distances between fibers.  Comparing
the images of $(y,0)$ and $(y',0)$ in the product metric gives
\[
 d(y,y')^2=d(\bar c y,\bar c y')^2+|s_c(y)-s_c(y')|^2.
\]
Thus $s_c$ is constant.  On any axis of $\gamma$ we see that
$s_\gamma=|\gamma|$ and that $\bar\gamma$ fixes the corresponding
transverse point.  By
Theorem~\ref{thm:transverse-successor-tree},
$|\mathcal F_{\mathcal P}|$ is an invariant closed convex subtree of
$T_{\mathcal P}$.  Nearest-point projection is $\gamma$-equivariant, so
$\gamma$ fixes a point of this subtree.  After barycentric subdivision its
fixed set is therefore a nonempty subtree.

A fixed vertex of $\mathcal T_\gamma$ is either an invariant type-$2$ edge
line or the midpoint of an invariant successor strip.  In the first case
$\gamma$ shifts the line by an integer number $r>0$ of type-$2$ edges, so
$\ell_2(\gamma)=2r$.  In the second case its restriction to the standard
strip is the shift $p_i\mapsto p_{i+m}$ for some $m>0$.  The middle axis
is translated by $m/2$, so $\ell_2(\gamma)=m$.  Along the oriented line each edge advances the
color by two, and along the strip each chamber step advances the
initial color by one.  Color preservation gives $3\mid r$ in the line
case and $3\mid m$ in the strip case.

It follows from $s_\gamma=|\gamma|$ that
$|\mathcal T_\gamma|\times\R$ is a closed $C_\gamma$-invariant
subset of $\Min(\gamma)$.  By Proposition~\ref{prop:centralizer-compactness}
a compact set $B\subset\Min(\gamma)$ meets every $C_\gamma$-orbit.
Its intersection with $|\mathcal T_\gamma|\times\R$ therefore meets
every orbit in this subset.  Projecting the intersection to the first
factor gives a compact set meeting every $Q_\gamma$-orbit, since
$\gamma$ acts trivially on $|\mathcal T_\gamma|$.

It remains to prove properness.  Let $K\subset|\mathcal T_\gamma|$ be
compact and put $L=|\gamma|$.  If a coset $q\in Q_\gamma$ satisfies
$qK\cap K\ne\varnothing$, choose a representative $c\in C_\gamma$ and
multiply it by a power of $\gamma$ so that its longitudinal translation in
the product splitting lies in $[0,L)$.  The normalized representative then
moves a point of $K\times\{0\}$ into $K\times[0,L]$.  Both sets are
compact, so properness of the $\Gamma$-action allows only finitely many such
representatives, hence only finitely many such cosets.  Thus the
$Q_\gamma$-action is proper.

After barycentric subdivision the action has no edge inversions.  A group
acting properly and cocompactly on a locally finite tree then has finite
cell stabilizers and finite quotient, and is finitely generated and virtually free
\cite{SerreTrees}.
\end{proof}

Proposition~\ref{prop:centralizer-compactness} also gives finitely many
conjugacy classes with $2|\gamma|\le n$, for every $n$.  This supplies
coefficientwise finiteness for the global series below.

\subsection{Vanishing outside edge directions}

To extend the definition to every conjugacy class, we must account for
axes which have no parallel edge line.  Branching in a parallel set can
occur only along an edge line.  This observation gives the required
vanishing without identifying the intrinsic Coxeter cells of $Y$.

\begin{proposition}[Non-edge directions]
\label{prop:nonedge-vanishing}
If the axes of $\gamma$ are not parallel to an edge successor line,
then $\Min(\gamma)$ is a flat plane and $C_\gamma\cong\Z^2$.
Consequently $Q_\gamma$ is virtually infinite cyclic and has rational
Euler characteristic zero.
\end{proposition}

\begin{proof}
Let $L$ be an axis and write $\Par(L)=T_L\times\R$.
Every geodesic line in a metric Euclidean building lies in a flat
apartment \cite[Definition~5.2 and Lemma~5.10]{CharneyLytchak}.
Such an apartment through $L$ supplies a bi-infinite line in $T_L$.
Suppose $y\in T_L$ is a branch point.  Three short transverse segments
from $y$, together with the longitudinal factor, give three flat
half-strips meeting along $\{y\}\times\R$.  At any point of this fiber
the link contains three normal directions at pairwise distance $\pi$.
This excludes points in triangle interiors, whose links are circles.
The fiber therefore lies in $Y^{(1)}$ and is an edge path by local
finiteness.  Its successive directions have link distance at least
$\pi$ by straightness and at most $\pi$ by the hexagon condition.
Thus it is an edge successor line parallel to $L$, a contradiction.
Thus $T_L$ has no branch point.  Since it contains a bi-infinite line,
it is that line, and $\Par(L)$ is a flat plane $A$.

The plane $A$ is a subcomplex for the prescribed triangles.  Indeed,
its intersection with a triangle interior is relatively closed by
completeness and relatively open by the local Euclidean disk argument
in the proof of Theorem~\ref{thm:transverse-successor-tree}.
Triangle-interior points are dense in $A$, so $A$ is a union of whole
triangles and their faces.  Developing them identifies $A$ with the
standard triangular lattice, with its proper three-coloring.

The isometry $\gamma$ preserves $A$.  A fixed-point-free Euclidean
plane isometry is a translation or a glide reflection.  In the triangular
lattice, the six directed edge directions have alternating types $1,2$.
The linear part of a color-preserving isometry preserves this alternation.
Among the six reflection axes of the regular hexagon, precisely the
three through opposite vertices preserve the alternation, and all three
are parallel to edges.  A color-preserving glide reflection therefore
has edge-parallel axes, contrary to the hypothesis.  Thus $\gamma$
translates $A$, and $\Min(\gamma)=A$ because every axis lies in
$\Par(L)$.

Every $c\in C_\gamma$ preserves $A$ and its translation direction.
Its linear part fixes that direction, so it is the identity or a
reflection whose mirror is parallel to it.  The latter would make the
translation direction edge-parallel by the color argument above.
Thus $C_\gamma$ acts by
translations on $A$.  The action is faithful by freeness of the deck
action, proper, and cocompact by
Proposition~\ref{prop:centralizer-compactness}.  A discrete cocompact group of
translations of a plane is a lattice of rank two.  Its quotient by
$\langle\gamma\rangle$ is virtually infinite cyclic.
\end{proof}

\begin{theorem}[Support of the centralizer weight]
\label{thm:global-support}
For every $\gamma\ne1$, the group $Q_\gamma$ is finitely generated and virtually
free.  Its weight $w(\gamma)=\chi_{\rm rat}(Q_\gamma)$ vanishes outside
$\mathcal A_1(\Gamma,Y)\sqcup\mathcal A_2(\Gamma,Y)$.
For classes in this union, $2|\gamma|$ is a positive multiple of three.
Inversion exchanges the two sets and preserves both $w(\gamma)$ and
$|\gamma|$.
\end{theorem}

\begin{proof}
Two distinct consistently oriented parallel edge lines bound a flat
strip with boundary in $Y^{(1)}$.  The open--closed argument in the proof
of Theorem~\ref{thm:transverse-successor-tree} tiles this strip by whole
triangles, without using the type of the second boundary.  In its
coordinates $q_{i,j}=(i+j/2,\sqrt3j/2)$, if the first row has type $d$,
proper coloring forces
$\tau(q_{i,j})\equiv c+di+2dj\pmod3$.  Each row therefore has type $d$.
Coincident lines plainly have the same type.  Thus $\mathcal A_1$ and
$\mathcal A_2$ are disjoint, and their union consists of all edge-parallel
classes.
Reversing an edge line exchanges types $1$ and $2$.
Also $C_{\gamma^{-1}}=C_\gamma$,
$\langle\gamma^{-1}\rangle=\langle\gamma\rangle$, and
$|\gamma^{-1}|=|\gamma|$.  Proposition~\ref{prop:centralizer-fixed-tree}
therefore gives virtual freeness and the divisibility by three in both directions.
Proposition~\ref{prop:nonedge-vanishing} treats all remaining classes.
\end{proof}

\paragraph{\emph{The sign of the weight.}}
Write $F_r$ for the free group of rank $r$. The weight $w(\gamma)$ is
positive, zero, or negative according as $C_\gamma$ is infinite cyclic,
virtually $\Z^2$, or virtually $F_r\times\Z$ for some $r\ge2$.
Indeed, choose a finite-index free subgroup $F_r\le Q_\gamma$. Then
$w(\gamma)=(1-r)/[Q_\gamma:F_r]$. Lifting a free basis gives a section
over $F_r$. Since $\gamma$ is central in $C_\gamma$, the preimage of
$F_r$ is isomorphic to $F_r\times\langle\gamma\rangle$. For $r=0$,
$C_\gamma$ is torsion-free and virtually cyclic, hence infinite cyclic.

\begin{definition}[Global and directional group zeta functions]
\label{def:group-zeta}
Define the global group zeta by
\begin{equation}\label{eq:global-group-zeta}
 Z^{\mathrm{g}}_\Gamma(Y,u)
 =\exp\left(\sum_{[\gamma]\ne[1]}
       w(\gamma)u^{2|\gamma|}\right).
\end{equation}
We omit zero-weight summands before forming the series, since
$2|\gamma|$ need not be integral outside the edge directions.  The
support theorem and bounded-length finiteness then give an element of
$\mathbb Q[[u]]$.

With the same length convention, define the directional factors by
\begin{equation}\label{eq:group-zeta}
 Z^{\mathrm{g}}_{\Gamma,d}(Y,u)
 =\exp\left(\sum_{[\gamma]\in\mathcal A_d(\Gamma,Y)}
       w(\gamma)u^{2|\gamma|}\right),\qquad d=1,2.
\end{equation}
\end{definition}

The restriction to edge directions follows from the support theorem.
Since inversion preserves translation length, Theorem~\ref{thm:global-support} gives
\begin{equation}\label{eq:global-directional-factorization}
 Z^{\mathrm{g}}_\Gamma(Y,u)
 =Z^{\mathrm{g}}_{\Gamma,1}(Y,u)Z^{\mathrm{g}}_{\Gamma,2}(Y,u)
 =\bigl(Z^{\mathrm{g}}_{\Gamma,2}(Y,u)\bigr)^2.
\end{equation}
The type-$1$ group factor here has degree $2|\gamma|$, whereas the
type-$1$ geometric edge zeta uses one unit per edge.  These are different
length conventions.

\subsection{From transverse stabilizers to closed geodesics}

For a proper cocompact action of a virtually free group $Q$ on a tree
without edge inversions,
\begin{equation}\label{eq:weighted-tree-euler}
 \chi_{\rm rat}(Q)
 =\sum_{[v]\in Q\backslash T^{(0)}}\frac1{|Q_v|}
  -\sum_{[e]\in Q\backslash T^{(1)}}\frac1{|Q_e|}.
\end{equation}
Indeed, choose a finite-index normal free subgroup $F\triangleleft Q$
(replace any finite-index free subgroup by its core).  Since cell stabilizers
are finite, $F$ acts freely on $T$.  Thus $\chi(F)$ is the ordinary
vertex-minus-edge count of $F\backslash T$.  A $Q$-cell orbit with
stabilizer $Q_\sigma$ splits into $[Q:F]/|Q_\sigma|$ $F$-orbits, because
$F\cap Q_\sigma=1$.  Dividing by $[Q:F]$ gives
\eqref{eq:weighted-tree-euler}.

A period closed by $\gamma$ can traverse a shorter cycle several times.
To recover this repetition number from a line or strip $\sigma$
preserved by $\gamma$, we look for the smallest positive shift along
$\sigma$ realized by a deck transformation.  Let $D_\sigma$ be the
stabilizer of $\sigma$ in $\Gamma$ preserving its positive longitudinal
direction.
The longitudinal shift is an integer in edge units for a line and in
half-edge units for a strip.  An element with zero shift fixes a point
of the line or the strip's middle axis and is trivial by freeness of the
deck action.  Thus the shift embeds $D_\sigma$ in $\Z$, and
$D_\sigma$ is cyclic.  Since $\gamma\in D_\sigma$, every element of $D_\sigma$ commutes
with $\gamma$.  Conversely, an element of $C_\gamma$ stabilizing $\sigma$
cannot reverse its longitudinal direction.  Thus $D_\sigma$ is exactly the
$C_\gamma$-stabilizer of $\sigma$, and
\begin{equation}\label{eq:object-stabilizer-v6}
 D_\sigma=\langle\delta_\sigma\rangle,
 \qquad
 \gamma=\delta_\sigma^{k_\sigma}
\end{equation}
for a unique $k_\sigma\ge1$.  The quotient by $\delta_\sigma$ is the primitive closed edge or chamber
geodesic carried by $\sigma$.  Indeed, if it were a nontrivial repetition,
its primitive root would lift to the same line or strip and would close it by
a positive element of $D_\sigma$ with smaller shift, contradicting the choice
of the generator $\delta_\sigma$.  Since
$\gamma=\delta_\sigma^{k_\sigma}$, quotienting by $\gamma$ repeats this
primitive closed object exactly $k_\sigma$ times.  Thus $k_\sigma$ is its
repetition number.

\begin{proposition}[Centralizer coefficient]
\label{prop:centralizer-coefficient-v6}
For every type-$2$ admissible $\gamma$,
\begin{equation}\label{eq:centralizer-coefficient-v6}
 \chi_{\rm rat}(Q_\gamma)
 =\sum_{[L]}\frac1{k_L}
  -\sum_{[S]}\frac{(-1)^{\ell_2(\gamma)}}{k_S},
\end{equation}
where the first sum runs over $C_\gamma$-orbits of $\gamma$-invariant
type-$2$ edge lines and the second over $C_\gamma$-orbits of
$\gamma$-invariant successor strips.
\end{proposition}

\begin{proof}
Apply \eqref{eq:weighted-tree-euler} to the action of $Q_\gamma$ on
$\mathcal T_\gamma$.

For a fixed line $L$, its stabilizer in $Q_\gamma$ is
$D_L/\langle\gamma\rangle$, of order $k_L$, so the corresponding vertex
contributes $1/k_L$.

Now let $S$ be a fixed strip and write $k=k_S$.  Its midpoint is a vertex of
$\mathcal T_\gamma$ with stabilizer of order $k$, hence contributes $1/k$.
If $\gamma$ exchanges the two boundary lines, there are no fixed half-edges,
so the total contribution of $S$ is $+1/k$.  If $\gamma$ preserves the two
boundaries, the fixed half-edges have total weight $2/k$.  Indeed, if the
primitive generator $\delta_S$ preserves the boundaries, they form two
orbits with stabilizer of order $k$.  If $\delta_S$ exchanges them, then
$k$ is even and they form one orbit whose stabilizer consists of the even
powers of $\delta_S$ modulo $\langle\gamma\rangle$, hence has order
$k/2$.  Thus, whenever $\gamma$ preserves the boundaries, the total
contribution is
$1/k-2/k=-1/k$.

On the standard strip, the shift $p_i\mapsto p_{i+m}$ exchanges the boundary
lines exactly when $m$ is odd.  By the proof of
Proposition~\ref{prop:centralizer-fixed-tree}, $m=\ell_2(\gamma)$.
Therefore both cases are
$-(-1)^{\ell_2(\gamma)}/k_S$, proving the formula.
\end{proof}

Each fixed line vertex or strip midpoint represents a closed geodesic
whose repetition number is the order of its stabilizer in $Q_\gamma$.
The half-edges record incidences between a strip and its boundary lines.
Their contribution accounts for the sign of the chamber term.

Write $\operatorname{hol}(P)$ for the holonomy conjugacy class of a
closed successor geodesic $P$.  By Proposition~\ref{prop:lifted-successor-objects},
every closed type-$2$ edge or chamber geodesic has type-$2$ admissible holonomy.

\begin{lemma}[Holonomy correspondence]
Fix a type-$2$ admissible $\gamma$.  Taking one period under $\gamma$
gives a bijection from $C_\gamma$-orbits of $\gamma$-invariant oriented
type-$2$ lines to closed type-$2$ edge geodesics with holonomy $[\gamma]$,
up to cyclic shift.  The same correspondence identifies orbits of
$\gamma$-invariant successor strips with closed chamber geodesics of
that holonomy.  In both cases the repetition number is $k_\sigma$.
\end{lemma}

\begin{proof}
Lift one period of the closed geodesic and choose the lift so that
$\gamma$ is its closing element.  Continuing periodically gives the
invariant line or strip $\sigma$, and \eqref{eq:object-stabilizer-v6}
gives its repetition number.  If two such lifts project to the same
cycle, align their initial pointed states after a cyclic shift.  The
deck transformation $g$ identifying those states carries the first
oriented lift to the second, say $\sigma'$.  On $\sigma'$ both
$g\gamma g^{-1}$ and $\gamma$ translate by the same positive
longitudinal shift.  The shift is injective on $D_{\sigma'}$, so
$g\gamma g^{-1}=\gamma$.  Conversely, a translate by $C_\gamma$ has
the same closing element and projects to the same cyclic geodesic.
\end{proof}

Using the lemma, we can write Proposition~\ref{prop:centralizer-coefficient-v6}
as
\begin{equation}\label{eq:holonomy-coefficient}
\begin{aligned}
 \chi_{\rm rat}(Q_\gamma)
 &=\sum_{\substack{[P]\in\mathcal C_{1,2}\\
                   \operatorname{hol}(P)=[\gamma]}}
       \frac1{\nu(P)}\\
 &\quad-
   \sum_{\substack{[P]\in\mathcal C_2\\
                   \operatorname{hol}(P)=[\gamma]}}
       \frac{(-1)^{\ell_c(P)}}{\nu(P)}.
\end{aligned}
\end{equation}
Here every cycle in either sum has color length
$\ell_c(P)=\ell_2(\gamma)$.

\begin{theorem}[Group--geometric zeta identity]
\label{thm:group-geometric}
For every finite connected abstract affine complex of type $\wt A_2$,
\begin{equation}\label{eq:group-geometric}
 Z^{\mathrm{g}}_{\Gamma,2}(Y,u)
 =\frac{Z_{1,2}(X,u)}{Z_2(X,-u)}.
\end{equation}
Both directional group zeta functions and the global one are rational
functions with expansions in $1+u^3\Z[[u^3]]$.  Moreover,
\begin{equation}\label{eq:mixed-group-weak-a2}
 Z_{1,1}(X,u)Z^{\mathrm{g}}_{\Gamma,2}(Y,u)
 =(1-u^3)^{\chi(X)}M(X,u)^{-1}.
\end{equation}
\end{theorem}

\begin{proof}
Multiply \eqref{eq:holonomy-coefficient} by
$u^{\ell_2(\gamma)}$ and sum over $\mathcal A_2(\Gamma,Y)$.  By
coefficientwise finiteness and the holonomy correspondence,
\begin{align*}
 \log Z^{\mathrm{g}}_{\Gamma,2}(Y,u)
 &=\sum_{[P]\in\mathcal C_{1,2}}
     \frac{u^{\ell_c(P)}}{\nu(P)}
   -\sum_{[P]\in\mathcal C_2}
     \frac{(-u)^{\ell_c(P)}}{\nu(P)}\\
 &=\log Z_{1,2}(X,u)-\log Z_2(X,-u)
\end{align*}
by \eqref{eq:all-closed-expansion}.  Exponentiating proves
\eqref{eq:group-geometric}.  The right side is
$\det(I+uT_2)/\det(I-u^2T_{1,2})$, a quotient of integral polynomials
with constant term one.  Every primitive period is divisible by three.
The Euler products thus give the asserted powers of $u$, and
\eqref{eq:global-directional-factorization} gives the result for both
directions and their product.  Multiplying \eqref{eq:group-geometric}
by $Z_{1,1}(X,u)$ and using \eqref{eq:known-main} proves
\eqref{eq:mixed-group-weak-a2}.
\end{proof}

Together with \eqref{eq:global-directional-factorization}, the theorem
gives the global identity
\begin{equation}\label{eq:global-geometric}
 Z^{\mathrm{g}}_\Gamma(Y,u)
 =\left(\frac{Z_{1,2}(X,u)}{Z_2(X,-u)}\right)^2.
\end{equation}
In particular, the global group zeta is rational.

\subsection{Primitive conjugacy classes}

In odd degree a closing element determines its chamber strip uniquely.
This singles out a part of the primitive length spectrum of $\Gamma$
that can be read directly from the chamber successor matrix.

\begin{corollary}[Odd chamber periods]\label{cor:odd-holonomy}
Let $n$ be a positive odd integer.  Holonomy gives a bijection between
primitive closed chamber geodesics of length $n$, up to cyclic shift,
and primitive classes $[\gamma]\in\mathcal A_2(\Gamma,Y)$ with
$2|\gamma|=n$.  Each such $\gamma$ generates its centralizer.
The common cardinality is
\[
 \frac{1}{n}\sum_{d\mid n}\mu(d)\operatorname{tr}(T_2^{\,n/d}),
\]
where $\mu$ is the M\"obius function.
\end{corollary}

\begin{proof}
Fix a representative $\gamma$ of a class in $\mathcal A_2(\Gamma,Y)$
with $2|\gamma|=n$.  Its fixed transverse tree
$\mathcal T_\gamma$ is nonempty by
Proposition~\ref{prop:centralizer-fixed-tree}.  An invariant edge line
would give an integral translation length.  Hence the tree has no line
vertex.  The path between any two distinct strip midpoints passes
through a line vertex, so the fixed tree consists of the midpoint of
a single strip $S$.  The element $\gamma$ exchanges its boundary lines.

Every element of $C_\gamma$ preserves $S$ and its longitudinal
orientation.  By \eqref{eq:object-stabilizer-v6} this centralizer
is the infinite cyclic group $D_S$.  Every root of $\gamma$ lies in
$C_\gamma$.  Thus $\gamma$ is primitive in $\Gamma$ exactly when it
is the positive generator of $D_S$, the element closing the primitive
chamber cycle on $S$.  The strip--holonomy correspondence preceding
Theorem~\ref{thm:group-geometric} gives the asserted bijection.
Finally, a primitive chamber cycle of length $r$ contributes $r$ to
$\operatorname{tr}(T_2^n)$ whenever $r\mid n$.  M\"obius inversion gives
the count.  The pointing advances the initial vertex color by one at
each step, so only multiples of three can occur as chamber periods.
\end{proof}

The logarithmic definition can be regrouped into ordinary Euler factors
when primitive roots and their repetitions behave uniformly.  We state
the conditions explicitly, since neither follows from the hypotheses
on $X$.

\begin{proposition}[Primitive Euler product]
\label{prop:primitive-product}
Call an element primitive if it is not a proper power.  Suppose every
nonidentity conjugacy class has a unique expression $[\delta^k]$, with
$k\ge1$ and $[\delta]$ primitive, and suppose
$C_\Gamma(\delta^k)=C_\Gamma(\delta)$ for every primitive $\delta$ and
every $k\ge1$.  Then
\begin{equation}\label{eq:primitive-product}
 Z^{\mathrm{g}}_\Gamma(Y,u)
 =\prod_{[\delta]\in\operatorname{Prim}(\Gamma)}
       (1-u^{2|\delta|})^{-w(\delta)}.
\end{equation}
We interpret every zero-weight factor as $1$.
\end{proposition}

\begin{proof}
Write $C=C_\Gamma(\delta)$.  The exact sequence
\[
 1\longrightarrow\langle\delta\rangle/\langle\delta^k\rangle
 \longrightarrow C/\langle\delta^k\rangle
 \longrightarrow C/\langle\delta\rangle\longrightarrow1
\]
has kernel of order $k$.  A finite-index free subgroup $F$ of the
middle group meets this kernel trivially.  Its image $\bar F$ in the
last group is isomorphic to $F$ and has index
$[C/\langle\delta^k\rangle:F]/k$.  The definition of rational Euler
characteristic therefore gives $w(\delta^k)=w(\delta)/k$.
Since $|\delta^k|=k|\delta|$, unique positive-power decomposition now
gives
\[
 \log Z^{\mathrm{g}}_\Gamma(Y,u)
 =\sum_{[\delta]\in\operatorname{Prim}(\Gamma)}w(\delta)
       \sum_{k\ge1}\frac{u^{2k|\delta|}}k
 =-\sum_{[\delta]\in\operatorname{Prim}(\Gamma)}
       w(\delta)\log(1-u^{2|\delta|}).
\]
All rearrangements are coefficientwise finite.  Exponentiation proves
the formula.
\end{proof}

Without these conditions, a factor with one fixed exponent for each
primitive class need not reproduce the transverse Euler count.
Section~\ref{ex:klein-bottle} gives an explicit failure.

\section{Classical specialization and examples}
\label{sec:examples}

\subsection{The regular \texorpdfstring{$\PGL_3$}{PGL3} case}

Let $Y$ be the Bruhat--Tits building of $\PGL_3(F)$ over a
nonarchimedean local field $F$, and let $\Gamma$ be a torsion-free,
cocompact, type-preserving lattice for which $X=\Gamma\backslash Y$ is
a simplicial complex.  Assume $\Gamma$ is regular, in the sense that
every nonidentity element has torus centralizer in the ambient group
\cite{KL-PGL3-preprint}.  A torus anisotropic modulo the center fixes a
point in the building, so it contains no nonidentity element of $\Gamma$.
The remaining possibilities are a split element (three eigenvalues in
$F$) and a rank-one-split element (one eigenvalue in $F$ and two
conjugate over a quadratic extension).  Their centralizers in $\Gamma$
are respectively $\Z^2$ and infinite cyclic
\cite[Proposition~3.4.1]{KL-PGL3-preprint}.  A split element has
$w(\gamma)=0$.  In the rank-one-split case, write
$C_\gamma=\langle\gamma_0\rangle$ with
$\gamma=\gamma_0^k$ and $k>0$.  Then $w(\gamma)=1/k$.

For $k\ne0$, the ambient centralizers of $\gamma$ and $\gamma^k$ are
maximal tori by regularity.  The former is contained in the latter,
so they agree, as do their intersections with $\Gamma$
\cite[Section~3.8]{KL-PGL3-preprint}.  Every root of $\gamma$ lies in
its free abelian centralizer, where the maximal positive root is unique.
Thus Proposition~\ref{prop:primitive-product} applies, and precisely
the primitive classes with cyclic centralizer have nontrivial factors.

Kang and Li use $Z^{\rm KL}_1=Z_{1,1}$ and $Z^{\rm KL}_2=Z_2$.
Reversing a type-$1$ edge geodesic doubles its color length, so
$Z_{1,2}(X,u)=Z^{\rm KL}_1(X,u^2)$.
With this normalization, the group-zeta identity in the arXiv version
of Kang and Li \cite[Theorem~10.3.1]{KL-PGL3-preprint} reads
\[
 Z_-(\Gamma,u)
 =\frac{Z_1^{\rm KL}(X,u^2)}{Z_2^{\rm KL}(X,-u)}.
\]
Combining this with Theorem~\ref{thm:group-geometric} gives
\begin{equation}\label{eq:pgl3-group-specialization}
 Z^{\mathrm{g}}_{\Gamma,2}(Y,u)=Z_-(\Gamma,u).
\end{equation}
Thus the directional construction recovers the classical negative-type
factor.  Our full function is $Z_-(\Gamma,u)^2$ under the symmetric
metric normalization.  Kang--Li instead use the canonical algebraic
length, which distinguishes the two orientations, and define their
full group zeta as $Z_+(\Gamma,u)Z_-(\Gamma,u)$
\cite[Sections~10.1--10.3]{KL-PGL3-preprint}.
In the arXiv version they call an element primitive when it generates
its centralizer.  For a regular lattice this selects the primitive
rank-one-split classes \cite[Lemma~10.2.1]{KL-PGL3-preprint}.
In Proposition~\ref{prop:primitive-product}, primitive means
not a proper power, and classes with vanishing Euler weight remain in
the indexing set.

In particular, the finite quotient determines the primitive
rank-one-split length spectrum in either chosen orientation.
Indeed, let $a_n$ count the primitive type-$2$ rank-one-split
classes with $2|\gamma|=n$.  By the preceding centralizer computation,
\[
 \frac{Z_{1,2}(X,u)}{Z_2(X,-u)}
 =\prod_{n\ge1}(1-u^n)^{-a_n}.
\]
Let $b_m=m[u^m]\log Z^{\mathrm{g}}_{\Gamma,2}(Y,u)$.  The finite
determinants in Section~\ref{sec:weak-a2} give
\[
 b_m=\begin{cases}
  \operatorname{tr}(T_2^m), & m\text{ odd},\\
  2\operatorname{tr}(T_{1,2}^{m/2})-\operatorname{tr}(T_2^m),
     & m\text{ even}.
 \end{cases}
\]
Since $b_m=\sum_{r\mid m}r a_r$, the number of classes of degree $n$
is $a_n=n^{-1}\sum_{d\mid n}\mu(d)b_{n/d}$.

For an arithmetic example, take $F=K_v$ for a global function field
$K$ and a place $v$ where a central division algebra $D/K$ of degree
three splits.  Let $\mathcal O$ be an order in $D$ over the ring of
functions regular away from $v$, and suppose $\Gamma$ is contained in
the projective image of $\mathcal O^\times$.  A lift $g\in\mathcal O^\times$ of a
rank-one-split element generates a field $E=K[g]$, since $D$ is a
division algebra.  The three distinct eigenvalues of $g$ give
$[E:K]=3$.  Over $K_v$ its minimal polynomial has one linear and one
irreducible quadratic factor.  Thus
\[
 E\otimes_K F\cong F\times L,\qquad [L:F]=2.
\]
To read the chamber degree $2|\gamma|$ from this arithmetic
representative, we compute how its square translates a line of lattice
classes in the building.  Write $g=(a,b)$ in
$F^\times\times L^\times$, let $v_F$ be the normalized valuation,
and put $h=v_F(N_{L/F}b)$.  The two conjugates of $b$ generate the
same fractional ideal of $\mathcal O_L$.  Hence
$b^2\mathcal O_L=(N_{L/F}b)\mathcal O_L=\pi^h\mathcal O_L$ for a
uniformizer $\pi$ of $F$.  Under the regular action of
$F\times L$ on $F\oplus L$, the lattice classes
$[\pi^j\mathcal O_F\oplus\mathcal O_L]$, $j\in\Z$, form an edge
line in an apartment obtained from an $\mathcal O_F$-basis of
$\mathcal O_L$ and a basis of the first summand.  On this line $g^2$
shifts $j$ by $2v_F(a)-h$.  The shift is nonzero, since $\gamma^2$
acts freely.  The line is therefore an axis of $\gamma^2$, and the
absolute shift is $|\gamma^2|=2|\gamma|$.  Scaling a local lift
adds $2v_F(\lambda)$ to both $2v_F(a)$ and $h$.
For the chosen integral lift, the reduced norm $aN_{L/F}(b)$ is a unit away from $v$ and is therefore
constant by the product formula.  It follows that
\[
 2|\gamma|=|2v_F(a)-h|=3|v_F(a)|.
\]
In particular, odd degree forces $L/F$ to be ramified, since norms
from an unramified quadratic extension have even valuation.

In the tree case Deitmar relates geodesic counts to class numbers by
counting embeddings of quadratic orders and determining the period of
a primitive unit \cite{Deitmar-orders}.  For a division algebra of
prime degree over a global function field, Deitmar and McCallum
\cite[Lemma~5.3]{DM} count embeddings inducing a prescribed order
that is maximal wherever the algebra ramifies, up to conjugation by the units
of a fixed maximal order.  Refining $a_n$ by the isomorphism class of
$E\cap\mathcal O$ also requires fixing the degree and imposing
primitivity in $\Gamma$.

\subsection{Three examples}

The examples below isolate the three behaviors already visible in the
proof.  Let $\AffA$ be the triangular tiling with vertices $\Z^2$, edge
differences $\pm(1,0),\pm(0,1),\pm(1,1)$, and coloring
$\tau(i,j)=i+j\pmod3$.  We realize $(i,j)$ at the Euclidean point
$(i-j/2,\sqrt3 j/2)$, so all three edge directions have unit length.

\paragraph{\emph{Cancellation on the apartment torus.}}
Let $\Lambda=\langle(3,0),(0,3)\rangle\cong\Z^2$ and
$X_{\rm tor}=\Lambda\backslash\AffA$.  Every nonidentity element has
centralizer $\Lambda$, so $C_\gamma/\langle\gamma\rangle$ is virtually
infinite cyclic and has rational Euler characteristic zero.  Hence every
coefficient vanishes and
\[
 Z^{\mathrm{g}}_{\Lambda,2}(\AffA,u)
 =\frac{Z_{1,2}(X_{\rm tor},u)}{Z_2(X_{\rm tor},-u)}=1.
\]
One can also see this on the successor permutations.  In each of
the three type-$2$ directions there are three edge lines and three
intervening strips modulo $\Lambda$.  Translation through three edges
gives the least period on each line and advances six chambers on each
strip.  Thus
\[
 Z_{1,2}(X_{\rm tor},u)=Z_2(X_{\rm tor},u)=(1-u^6)^{-9}.
\]
The full group zeta is $1$ as well.  The cancellation holds separately
in each translation class.

\paragraph{\emph{Two glides with the same square on the Klein bottle.}}
\label{ex:klein-bottle}
Define
\[
 T(i,j)=(i+4,j+2),
 \qquad
 h(i,j)=(-i-1,-i+j-5).
\]
These isometries preserve the coloring and satisfy
\[
 h^2(i,j)=(i,j-9),
 \qquad
 hTh^{-1}=T^{-1}.
\]
The quotient $X_{\rm Kl}=\langle T,h\rangle\backslash\AffA$ is the
Klein bottle of \cite{KLWweakA2}, with $h=g^{-1}$ in the notation of
that paper.  This choice orients the glide in the type-$2$ direction
$(0,-1)$.  Since $h^2$ translates by nine edges, $|h|=9/2$ and its
degree is $9$.

The relation $hTh^{-1}=T^{-1}$ puts every element in the form
$T^n h^m$.  Its shift along $(0,-1)$ determines $m$ since the vector
of $T$ is perpendicular to that direction, and then $n$ is unique.  For odd
$m>0$, conjugation by $T$ adds two to $n$, and conjugation by $h$
negates $n$.  Thus there are exactly two classes for each such $m$,
represented by $h^m$ and $(hT)^m$.  The same relation shows that
their centralizers are generated by $h$ and $hT$, respectively.
Each class has weight $1/m$.  For even $m$ the element is a
translation.  A noncentral translation has centralizer
$\langle T,h^2\rangle\cong\Z^2$, and a central translation has the whole
group as centralizer.  In both cases the quotient by a nonidentity
translation is virtually infinite cyclic, so the translation has weight zero.
With $x=u^9$,
\begin{equation}\label{eq:klein-directional-factor-v6}
 \frac{Z_{1,2}(X_{\rm Kl},u)}{Z_2(X_{\rm Kl},-u)}
 =\exp\left(2\sum_{\substack{m\ge1\\m\text{ odd}}}\frac{x^m}{m}\right)
 =\frac{1+x}{1-x}.
\end{equation}
The full group zeta is $((1+x)/(1-x))^2$.  Assigning $(1-x)^{-1}$
to each primitive positive glide would give $(1-x)^{-2}$ for the
directional factor.  The discrepancy first occurs at the common
square $(hT)^2=h^2$.

We can check the coefficient of $[h^2]u^{18}$ directly.  Every line
or strip closed by $h^2$ runs in direction $(0,-1)$.  Index the lines
by their first coordinate $i$ and the strips by the pair of lines
$i,i+1$.  Modulo $T$ these indices belong to $\Z/4\Z$.  On lines
$h$ sends $i$ to $-i-1$, giving two orbits of size two.  On strips
it sends $i$ to $-i-2$, fixing $1,3$ and exchanging $0,2$.  A fixed
index admits a closing glide after adjustment by a power of $T$.
An exchanged index first returns under $h^2$.  Hence there are two
primitive edge cycles of color length $18$, two primitive chamber
cycles of length $9$, and one primitive chamber cycle of length $18$
in this direction.  The two short cycles close in the two glide
classes by Corollary~\ref{cor:odd-holonomy}.  At the common square
\eqref{eq:holonomy-coefficient} gives
\[
 w(h^2)=2-\left(\tfrac12+\tfrac12+1\right)=0.
\]
Thus a primitive cycle and repetitions of shorter cycles can contribute
to the same class.  The denominators record the repetitions of the
cycles themselves.

\paragraph{\emph{Transverse Euler weights on graph cylinders.}}
Here the transverse multiplicity is the Euler characteristic of a graph.
Let $G$ be a finite connected simple bipartite graph of minimum degree two, with bipartition $V_0\sqcup V_1$,
and let $m\ge1$.  Give each edge of $G$
length $\sqrt3/2$ and form $|G|\times(\R/3m\Z)$.  Over
$v\in V_\epsilon$, place vertices at heights $k+\epsilon/2$, color them by
$2k+\epsilon\pmod3$, and triangulate each band by the standard strip.
Denote the resulting complex by $X_{\rm gc}(G,m)$.  We include just
the triangles of these bands.  Distinct bands meet exactly in the
vertical circle over a common endpoint, if there is one.  The period
$3m\ge3$ keeps the two vertical neighbors distinct.  In the link at
a vertex over $v$, each incident band gives one path of length three
between the vertical directions.  The paths have disjoint interiors,
so the link is a theta graph with $\deg_G(v)$ branches.  Vertical
panels over $v$ lie in $\deg_G(v)$ chambers and all other panels are
thin.  This verifies the weak-link hypothesis.  We have
\[
 \pi_1(X_{\rm gc}(G,m))\cong\pi_1(G)\times\langle a\rangle,
 \qquad
 \ell_2(a)=6m,
\]
where $a$ is the positive height generator.  For $k\ge1$,
\[
 Q_{a^k}\cong\pi_1(G)\times(\Z/k\Z),
 \qquad
 \chi_{\rm rat}(Q_{a^k})=\frac{\chi(G)}k.
\]
Any nonvertical element has rank-two abelian centralizer and
therefore zero weight.  Hence
\begin{equation}\label{eq:graph-cylinder-factor-v6}
 \frac{Z_{1,2}(X_{\rm gc}(G,m),u)}{Z_2(X_{\rm gc}(G,m),-u)}
 =(1-u^{6m})^{-\chi(G)}.
\end{equation}
The full group zeta is $(1-u^{6m})^{-2\chi(G)}$.
This family shows that a nonzero transverse Euler multiplicity need not
be positive.

\section{What the parabolic Poincar\'e series detects}
\label{sec:parabolic-detection}

The group zeta counts conjugacy classes by their centralizer weights.
Which of these counts can one read from walks between chambers alone?
We use the parabolic Poincar\'e series of the model affine Weyl group,
with coefficients given by panel crossings in $X$.  For building
quotients these series occur in the straight-strip formula of
Kang--McCallum \cite{KangMcCallum} and the geodesic-tube theory of
Kang--Yu \cite{KangYuTubes}.

\subsection{Panel crossings and the scalar identity}
Let $W$ be the model affine Weyl group of type $\wt A_2$, with
simple reflections indexed by $S=\{0,1,2\}$.  For $I\subseteq S$
let $W_I=\langle s_i:i\in I\rangle$.  These groups specify the allowed
words independently of the fundamental group of $X$.

On the $N=|X^{(2)}|$ ordinary chambers of $X$, put $D_i(C,C')=1$ if
$C'\ne C$ shares the panel of color $i$ with $C$, and zero otherwise.
For fixed $i$ the chambers are partitioned by these panels.  On the
$h$ chambers of a single panel the block $B$ of $D_i$ is the all-ones
matrix minus the identity.  Thus $B^2=(h-2)B+(h-1)I$, and for $h=2$
the block interchanges the two chambers.  The integer $h$ may vary
among blocks of the same matrix.

For a reduced expression $w=s_{i_1}\cdots s_{i_r}$ set
$D_w=D_{i_1}\cdots D_{i_r}$.  We verify independence of this choice
below.  Define
\[
 P_I(u)=\sum_{w\in W_I}D_wu^{\ell(w)},\qquad
 \operatorname{Alt}_X(u)=
 \prod_{I\subseteq S}\det P_I(u)^{(-1)^{3-|I|}}.
\]
The empty word acts by the identity, so $P_\varnothing=I_N$.
Writing $P_i=P_{\{i\}}$ and $P_{ij}=P_{\{i,j\}}$ for $i\ne j$, we have
\[
 P_i=I_N+uD_i,\qquad
 P_{ij}=I_N+u(D_i+D_j)+u^2(D_iD_j+D_jD_i)+u^3D_iD_jD_i.
\]
Only $P_S$ involves an infinite group.  Each length contains finitely
many words, so $P_I$ lies in $M_N(\Z[[u]])$ with constant term $I_N$.
All determinants and their inverses in the product are therefore
defined over $\Z[[u]]$.

\begin{theorem}[Parabolic series and the group zeta]
\label{thm:parabolic-detection}
For a finite connected abstract affine complex $X$ of type $\wt A_2$,
write $G_X(u)=Z^{\mathrm g}_\Gamma(Y,u)$.  In $\Z[[u]]$ we have
\begin{align}
 \operatorname{Alt}_X(u)&=Z_2(X,u)^2,\label{eq:parabolic-chambers}\\
 G_X(u)\operatorname{Alt}_X(-u)&=Z_{1,2}(X,u)^2.
 \label{eq:parabolic-group}
\end{align}
In particular,
\begin{equation}\label{eq:parabolic-odd}
 \frac{G_X(u)}{G_X(-u)}
 =\frac{\operatorname{Alt}_X(u)}{\operatorname{Alt}_X(-u)}.
\end{equation}
\end{theorem}

\begin{proof}
For $i\ne j$, a gallery of type $iji$ or $jij$ fixes its vertex
of the third color.  In that link let the initial and final flags
be $(p,L)$ and $(p',L')$.  A gallery changing point, line, point
must have the form
\[
 (p,L),\quad (q,L),\quad (q,L'),\quad (p',L').
\]
It exists precisely when $p\notin L'$ and $p'\notin L$.  Indeed,
$L\ne L'$ and their unique common point $q$ must differ from both
$p$ and $p'$.  Conversely, the two nonincidences ensure exactly
these conditions.  The dual argument for changing line, point, line
gives the same criterion, with the unique line through $p,p'$.
Thus $D_iD_jD_i=D_jD_iD_j$ entry by entry.  The word property for
Coxeter groups makes $D_w$ well defined and gives $D_xD_y=D_{xy}$
whenever lengths add.

Put $U=D_0D_1D_2$ and $V=D_0D_2D_1$.  Relabeling the nodes
$(1,2,3)$ as $(1,2,0)$ in the length-preserving factorization of
\cite[arXiv version, Theorem~3.5.4]{KangMcCallum} gives
\[
 P_S=(P_{12}P_2^{-1})(I-u^3V)^{-1}
           (P_{20}P_0^{-1})(I-u^3U)^{-1}(P_1^{-1}P_{10}).
\]
The first, third and fifth factors sum minimal coset representatives.
For instance, $P_{12}=(I+uD_1+u^2D_2D_1)P_2$ by length additivity.
The other two factors sum powers of the strip words $021$ and $012$.
Every element occurs exactly once with lengths adding, so only the
braid relations enter this ordered identity.

Taking determinants cancels the finite parabolic factors in
$\operatorname{Alt}_X$.  We obtain
\[
 \operatorname{Alt}_X(u)
 =\det(I-u^3U)^{-1}\det(I-u^3V)^{-1}.
\]
To compute the first return to a given initial color, order the
pointed chambers by initial color $0,1,2$.  Each block is indexed by the
ordinary chambers, since each has one pointing of a given color.  Then
\[
 I-uT_2=
 \begin{pmatrix}
 I&-uD_0&0\\
 0&I&-uD_1\\
 -uD_2&0&I
 \end{pmatrix}.
\]
Add $uD_1$ times the last block row to the second, then $uD_0$ times
the new second block row to the first.  The result is block lower
triangular with diagonal $I-u^3U,I,I$.  Hence
$\det(I-uT_2)=\det(I-u^3U)$, with one return factor for the three
starting colors.  Each $D_i$ is symmetric, and $V$ is a cyclic rotation
of $U^{\mathsf T}$.  The identity $\det(I-AB)=\det(I-BA)$ therefore
gives $\det(I-u^3V)=\det(I-u^3U)$.  This proves
\eqref{eq:parabolic-chambers} directly over $\Z[[u]]$.

Equation~\eqref{eq:global-geometric} now gives
\eqref{eq:parabolic-group}.  Every type-$2$ edge contributes two
units of color length, so $Z_{1,2}(X,-u)=Z_{1,2}(X,u)$.
Dividing the two evaluations of \eqref{eq:parabolic-group} proves
\eqref{eq:parabolic-odd}.
\end{proof}

The vertex polynomial enters through \eqref{eq:known-main}, which
together with \eqref{eq:parabolic-chambers} gives
\[
 \operatorname{Alt}_X(-u)
 =\left(\frac{Z_1(X,u)M(X,u)}{(1-u^3)^{\chi(X)}}\right)^2 .
\]

\subsection{Keeping the closing conjugacy class}
The scalar determinant identifies the two strip factors.  To retain
their orientations we lift the crossings before applying the
factorization.  Let $R=\mathbb Q[\Gamma]$ and let $\bar R=R/[R,R]$
be its additive cocenter, where $[R,R]$ is the linear span of
commutators.  The conjugacy classes form a basis of $\bar R$.
Indeed, $\alpha\beta$ and $\beta\alpha$ are conjugate, and
$\alpha\beta\alpha^{-1}-\beta$ is a commutator.  Write
$\iota[\gamma]=[\gamma^{-1}]$.  All products of matrix entries are
taken in the group algebra.  We use only the vector space structure
of $\bar R$.

Choose a lift $\widetilde C$ of each ordinary chamber.  With $\Gamma$
acting on the left, put $\alpha$ in row $C$, column $C'$ of
$\widetilde D_i$ if the color-$i$ crossing lifts from $\widetilde C$ to
$\alpha\widetilde C'$, and zero if there is no such crossing.  A second
crossing of weight $\beta$ ends at $\alpha\beta\widetilde C''$,
so products record paths in order.  Both words in a braid move keep
the same lifted vertex of the third color.  The covering identifies
its link with the link below, so the unique galleries in the flag
argument of Theorem~\ref{thm:parabolic-detection} have the same lifted
endpoint.  This proves the lifted braid relations.  The ordered
factorization therefore holds for
\[
 \widetilde P_I(u)=\sum_{w\in W_I}\widetilde D_wu^{\ell(w)}
       \in M_N(\Z[\Gamma][[u]]).
\]
All inverses in that factorization exist over this ring because the
constant matrices are identities.

Let $\operatorname{tr}_{\rm cyc}$ denote the sum of the diagonal entries
modulo commutators, taken coefficientwise.  For $F(0)=I$, take the
formal matrix logarithm over $R[[u]]$ before passing to the cocenter.
Set
\[
 \mathcal L(F)=\operatorname{tr}_{\rm cyc}(\log F),\qquad
 p(u)=\sum_{I\subseteq S}(-1)^{3-|I|}\mathcal L(\widetilde P_I(u)).
\]
Weighting the sums in \eqref{eq:all-closed-expansion} by the holonomy
classes of the cycles gives
\[
 e_2(u)=\sum_{[P]\in\mathcal C_{1,2}}
          \frac{\operatorname{hol}(P)}{\nu(P)}u^{\ell_c(P)},\qquad
 z_2(u)=\sum_{[P]\in\mathcal C_2}
          \frac{\operatorname{hol}(P)}{\nu(P)}u^{\ell_c(P)}.
\]
Similarly, put
\[
 g(u)=\sum_{[\gamma]\ne[1]}w(\gamma)[\gamma]u^{2|\gamma|},
\]
omitting zero weights as in \eqref{eq:global-group-zeta}.  The exponent
is a conjugacy invariant, since conjugation carries axes to axes
without changing translation length.

\begin{proposition}[Conjugacy-class refinement]
\label{prop:parabolic-classwise}
The series $p(u)$ is independent of the chosen lifts and satisfies
$p(u)=(1+\iota)z_2(u)$.  In the cocenter we have
\begin{equation}\label{eq:parabolic-classwise}
 g(u)+p(-u)=(1+\iota)e_2(u)
 \quad\text{in }\bar R[[u]].
\end{equation}
In particular, $[u^n]g(u)=[u^n]p(u)$ for every odd $n$.
\end{proposition}

\begin{proof}
Replacing $\widetilde C$ by $a_C\widetilde C$ sends $\alpha$ to
$a_C\alpha a_{C'}^{-1}$.  Thus the lifted crossing matrices and the
logarithms of the lifted series are conjugated by the same diagonal
matrix $\operatorname{diag}(a_C)$.  Cyclicity proves independence
of the lifts.  It also allows us to move every differentiated factor
to the front in the formal logarithm, giving
\[
 \frac{d}{du}\mathcal L(F)=\operatorname{tr}_{\rm cyc}(F^{-1}F').
\]
Applying the product rule to $FH$ and using cyclicity again gives
$\mathcal L(FH)=\mathcal L(F)+\mathcal L(H)$, since both sides have
zero constant term when $F(0)=H(0)=I$.
Thus the parabolic terms in the lifted factorization cancel, leaving
\[
 p(u)=\sum_{m\ge1}\frac{u^{3m}}m
 \left(\operatorname{tr}_{\rm cyc}(\widetilde U^m)
       +\operatorname{tr}_{\rm cyc}(\widetilde V^m)\right),
 \qquad
 \widetilde U=\widetilde D_0\widetilde D_1\widetilde D_2,\quad
 \widetilde V=\widetilde D_0\widetilde D_2\widetilde D_1.
\]

Lift each pointed state using its underlying chamber to form
$\widetilde T_2$.  In $\operatorname{tr}_{\rm cyc}(\widetilde T_2^n)$
each length-$n$ cycle $P$ contributes $n/\nu(P)$ copies of its
holonomy class.  Only $n=3m$ occurs.  The three return blocks have
equal cyclic trace by rotation, so
\[
 z_2(u)=\sum_{m\ge1}\frac{u^{3m}}{3m}
          \operatorname{tr}_{\rm cyc}(\widetilde T_2^{3m})
       =\sum_{m\ge1}\frac{u^{3m}}m
          \operatorname{tr}_{\rm cyc}(\widetilde U^m).
\]

Reversing a pointed step changes the prescribed color increment.
We therefore reverse crossings of \emph{ordinary} chambers.
Extend $\alpha^*=\alpha^{-1}$ linearly to $R$ and set
$(M^\dagger)_{ij}=(M_{ji})^*$.  A reverse crossing has inverse weight,
so $\widetilde D_i^\dagger=\widetilde D_i$.  The word for
$\widetilde V$ is a cyclic rotation of
$\widetilde U^\dagger=\widetilde D_2\widetilde D_1\widetilde D_0$.
Thus
\[
 \operatorname{tr}_{\rm cyc}(\widetilde V^m)
 =\operatorname{tr}_{\rm cyc}\bigl((\widetilde U^m)^\dagger\bigr)
 =\iota\operatorname{tr}_{\rm cyc}(\widetilde U^m).
\]
This proves $p(u)=(1+\iota)z_2(u)$.

Finally, let $g_2$ be the restriction of $g$ to
$\mathcal A_2(\Gamma,Y)$.  Equation~\eqref{eq:holonomy-coefficient}
gives $g_2(u)=e_2(u)-z_2(-u)$ class by class.  By
Theorem~\ref{thm:global-support}, $g=(1+\iota)g_2$.
Applying $1+\iota$ proves \eqref{eq:parabolic-classwise}, and the
odd-degree assertion follows since $e_2$ is even.
\end{proof}

Both $e_2$ and $z_2$ are supported on $\mathcal A_2(\Gamma,Y)$.
Since inversion carries this set to the disjoint set
$\mathcal A_1(\Gamma,Y)$, projecting $p$ onto the type-$2$ classes
recovers $z_2$.  Augmentation $[\gamma]\mapsto1$ instead sends $p$
to $\log\operatorname{Alt}_X$ and \eqref{eq:parabolic-classwise} to
the logarithm of \eqref{eq:parabolic-group}.

\begin{corollary}[Denominators of the class weights]
\label{cor:class-integrality}
Write $\mathcal D=(u/3)\,d/du$ and let $\mathcal C_{\Z}(\Gamma)$ be
the free abelian group on the conjugacy classes of $\Gamma$.
Then
\[
 \mathcal D g(u)+\mathcal D\bigl(p(-u)\bigr)
      =(1+\iota)\mathcal D e_2(u)
       \quad\text{in }\mathcal C_{\Z}(\Gamma)[[u^3]].
\]
For every class of nonzero weight and degree $n=2|\gamma|$ we have
$(n/3)w(\gamma)\in\Z$.  A primitive class has integral weight.
\end{corollary}

\begin{proof}
If $P=Q^{\nu(P)}$ with $Q$ primitive, applying $\mathcal D$ to its
term in $e_2$ or $z_2$ replaces $1/\nu(P)$ by
$\ell_c(Q)/3$, an integer by the return of the initial color.
The proposition gives the assertion for $p$ and $g$.  Taking the
coefficient of $[\gamma]u^n$ gives the denominator bound.
For primitive holonomy every contributing cycle is primitive, since
a repeated cycle closes by a proper power.  Hence the weight is an
integer by \eqref{eq:holonomy-coefficient}, inversion, and the
vanishing outside edge directions.
\end{proof}

\paragraph{\emph{A graph cylinder with two panel thicknesses.}}
The six bands of $X_{\rm gc}(K_{2,3},1)$ contain $36$ chambers.
The two trivalent vertices give six vertical panels of thickness
three, leaving $(3\cdot36-3\cdot6)/2=45$ thin panels.  The height
generator $a$ translates by three.  The five vertical circles give
coefficient $5$ at $[a]u^6$ in $e_2$, while $w(a)=5-6=-1$.

A crossing changes the lowest height by at most $1/2$.  Six crossings
closing by $a$ must all cross opposite the lowest vertex and stay in
one band.  Each band has two starts with lowest vertex of color zero
for $012012$.  Descending for $a^{-1}$ gives two starts with highest
vertex of color zero for $021021$.  Hence
\[
 \begin{array}{c|rr}
   & [a] & [a^{-1}]\\ \hline
   \operatorname{tr}_{\rm cyc}(\widetilde U^2) & 12 & 0\\
   \operatorname{tr}_{\rm cyc}(\widetilde V^2) & 0 & 12
 \end{array}\,.
\]
Half the first row gives $(6,0)$ for $[u^6]z_2$.  Half the row sum
gives $(6,6)$ for $[u^6]p$.  In each class
\eqref{eq:parabolic-classwise} reads $-1+6=5$.

\paragraph{\emph{Primitive classes in odd degree.}}
Put $a_m=m[u^m]\log\operatorname{Alt}_X(u)=2\operatorname{tr}(T_2^m)$
by \eqref{eq:parabolic-chambers}.  For odd $n$,
Corollary~\ref{cor:odd-holonomy} counts the primitive type-$2$
conjugacy classes with $2|\gamma|=n$ by
\[
 \frac{1}{2n}\sum_{d\mid n}\mu(d)\,a_{n/d}.
\]
For the Klein bottle, $a_9=36$ and $a_1=a_3=0$, recovering the two
glide classes $[h]$ and $[hT]$.  On the apartment torus all chamber
periods are even and $\operatorname{Alt}_X(u)=(1-u^6)^{-18}$.

\paragraph{\emph{A question in higher rank.}}
Which parallel faces and galleries form a transverse
cell complex in higher rank whose weighted Euler characteristic computes the
contribution of a closing class?  The Lefschetz formula of \cite{DK}
and the $\PGL_n$ geodesic zeta functions of \cite{KangYuPGLn} provide
two settings for this question.

\section*{Use of AI tools}
ChatGPT assisted with drafting, revision, proof checks, and example
computations.  Claude compared two drafts of the companion paper and
reviewed the coefficient and length conventions used here.

\end{document}